\documentclass[11pt,a4paper]{article}
\usepackage[T1]{fontenc}
\usepackage{lmodern,amsmath,amssymb,mathtools,microtype,xcolor}
\usepackage{amsthm}
\usepackage[a4paper,margin=25mm]{geometry}
\usepackage[numbers,sort&compress]{natbib}
\definecolor{linkblue}{HTML}{173D56}
\usepackage[colorlinks=true,allcolors=linkblue]{hyperref}
\hypersetup{pdftitle={Global contraction and relaxation in inhibitory noisy integrate-and-fire networks},pdfauthor={Dyuman Bhattacharya},pdfsubject={Nonlinear Fokker--Planck equations and global relaxation}}
\newtheorem{theorem}{Theorem}[section]
\newtheorem{lemma}[theorem]{Lemma}
\newtheorem{corollary}[theorem]{Corollary}
\theoremstyle{remark}

\numberwithin{equation}{section}
\newcommand{\R}{\mathbb R}
\newcommand{\dd}{\,\mathrm d}

\newcommand{\one}{\mathbf 1}
\allowdisplaybreaks[1]
\title{Global Contraction and Relaxation in Inhibitory Noisy Integrate-and-Fire Networks}
\author{Dyuman Bhattacharya\\[3pt]
\small Department of Physics and Astronomy, University of Waterloo,\\
\small Waterloo, Ontario, Canada\\
\small Correspondence: \href{mailto:d7bhatta@uwaterloo.ca}{d7bhatta@uwaterloo.ca}}
\date{}
\begin{document}
\maketitle
\begin{abstract}
For the instantaneous nonlinear noisy leaky integrate-and-fire equation with constant diffusion, we prove global exponential relaxation at every inhibitory strength and every pair of reset and firing voltages. The initial density is a smooth compactly supported probability density below threshold. The result includes negative thresholds relative to the leakage equilibrium and places no smallness restriction on the inhibitory coupling or on the perturbation from equilibrium. Both the firing rate and the density in a weighted integral norm converge with an explicit exponent independent of the coupling strength. To compare two solutions driven by their own firing rates, we translate the voltage and add a uniform density between the moving reset and threshold. Exponential averaging of the resulting measure produces a scalar profile whose inverse contracts in oscillation. Its mean fixes the remaining translation. A boundary flux identity transfers the contraction exponent to the physical observables. Every complete classical probability trajectory with bounded firing rate and uniformly bounded second moment is stationary.
\end{abstract}
\begin{center}\begin{minipage}{0.88\textwidth}\small
\end{minipage}\end{center}

\section{The relaxation problem}
The nonlinear noisy leaky integrate-and-fire (NNLIF) model describes a population of neurons that loses mass at the firing threshold and recovers it at the reset voltage. The rate of transfer is the outward probability flux. In an inhibitory network this flux also drives the entire population away from threshold. The question is whether instantaneous inhibition brings the voltage distribution and the firing rate to equilibrium, however strong the coupling. For a survey of the model and related partial differential equations in neuroscience, see Carrillo and Roux \cite{CRouxSurvey}.

Measure voltage from the leakage equilibrium and time in units of the leakage time. Let $a>0$ be the diffusion coefficient, $g_{\rm ph}>0$ the inhibitory coupling, and $V_R<V_F$ two finite voltages. On $\Omega=(-\infty,V_F)$ the probability density $p$ and firing rate $N$ satisfy
\begin{equation}\label{eq:model}
 p_t=a p_{vv}+\partial_v[(v+g_{\rm ph}N)p]+N\delta_{V_R},
 \qquad p(t,V_F)=0,\qquad N(t)=-a p_v(t,V_F^-).
\end{equation}
The density is continuous at reset, with $a[p_v]_{V_R^-}^{V_R^+}=-N$, and the probability current vanishes at $-\infty$. A classical probability solution has continuous density and firing rate, solves \eqref{eq:model} classically off reset, and has the indicated one-sided derivatives and flux balance. We use the classical initial-value problem of Carrillo, Gonz\'alez, Gualdani and Schonbek \cite{CGGS}.

C\'aceres, Carrillo and Perthame analysed stationary states, blow-up and the uncoupled evolution \cite{CCP}. Classical existence for inhibition follows from the Stefan formulation of \cite{CGGS}. Uniform firing-rate estimates and relative-entropy methods yield relaxation under suitable small-connectivity and initial-data hypotheses \cite{CPS}. For the excitatory case, Roux and Salort \cite{RouxSalort} studied blow-up and global existence. With synaptic delay, C\'aceres, Roux, Salort and Schneider \cite{CRSSDelay} established global well-posedness and small-connectivity convergence. For general connectivity, C\'aceres, Ca\~nizo and Ramos-Lora characterised linearized stability by a Laplace-transform criterion and proved nonlinear stability of a linearly stable equilibrium for sufficiently small perturbations in the instantaneous problem \cite[Theorems~1.2 and 4.2]{Spectral}. Rieutord and Salort \cite[Sect.~1.1]{RieutordSalort} identify global attraction under arbitrary instantaneous inhibition as an open problem. For sufficiently strong inhibition their analysis of large delays establishes convergence in a local Ces\`aro sense as the delay tends to infinity. The following theorem resolves the instantaneous question for smooth compactly supported probability data. It also covers thresholds below the leakage equilibrium, where the drift in the absence of feedback points toward the threshold throughout the voltage interval.

\begin{theorem}[Global exponential relaxation]\label{thm:main}
For every $a,g_{\rm ph}>0$ and $V_R<V_F$, equation \eqref{eq:model} has exactly one stationary probability density $p_*$, of firing rate $N_*>0$. For every nonnegative $p_0\in C_c^\infty(\Omega)$ of mass one the classical solution exists uniquely for all $t\ge0$ and satisfies
\begin{equation}\label{eq:mainrate}
 |N(t)-N_*|+\int_{-\infty}^{V_F}(1+v^2)|p(t,v)-p_*(v)|\dd v
 \le C e^{-\lambda t}.
\end{equation}
Here $C$ may depend on the parameters and the initial density. Put $F=V_F/\sqrt a$, $R=V_R/\sqrt a$ and $\Delta=F-R$. One may take
\begin{equation}\label{eq:fixedrate}
 c=\tfrac12(\sqrt{F^2+2}-F),\qquad
 \lambda=\min\!\left\{\tfrac12,\frac{1}{2(e^{c\Delta}-1)}\right\}.
\end{equation}
For $F>0$, $\min\{1,F/\Delta\}$ is also an admissible exponent.
\end{theorem}

The proof compares two solutions with different boundary fluxes. A time-dependent translation removes the input from the drift. Adding a uniform measure between the translated reset and threshold then cancels the firing rate in the evolution of the measure. Its ordinary second primitive suggests horizontal comparison, but its residual source can increase too rapidly near a negative threshold. We use the upper tail after an independent exponential displacement to the left. The exponential law serves two purposes. The drift produces a positive spatial average, which has the correct sign at a first contact, and the same exponential moment controls the contact at the far end of the voltage domain. The resulting comparison takes place on a fixed interval of mass levels.

\section{The augmented voltage distribution}\label{sec:aug}
The substitution $v=\sqrt a\,u$ replaces $p(t,v)$ by $\sqrt a\,p(t,\sqrt a\,u)$ and leaves the firing rate unchanged. We henceforth take $a=1$, $g=g_{\rm ph}/\sqrt a$, and use $v$ for the normalized voltage. The original and normalized weighted norms are equivalent. The weak balance for a smooth test $f$, initially compactly supported on the left, is
\begin{equation}\label{eq:weak}
 \frac{\mathrm d}{\mathrm dt}\int f p
 =\int [f''-(v+gN)f']p+N[f(R)-f(F)] .
\end{equation}
At equilibrium the current $-(v+gN_*)p_*-p_*'$ equals $N_*\one_{(R,F)}$. Integration from the threshold gives
\begin{equation}\label{eq:stat}
 p_*(v)=N_* e^{-(v+A_*)^2/2}\!
 \int_{\max(v,R)}^F e^{(y+A_*)^2/2}\dd y,\qquad A_*=gN_*.
\end{equation}
Normalizing this formula gives $A_*\tau(A_*)=g$, where
\[
 \tau(A)=\int_R^F\int_0^\infty e^{(y+A)r-r^2/2}\dd r\dd y .
\]
Indeed, set $r=y-v$ after reversing the integrals. The Gaussian gives finiteness and permits differentiation locally in $A$. Since $\tau(0)>0$ and $\tau'>0$, the equation has a unique positive root. Formula \eqref{eq:stat} verifies the interface and flux conditions and has a Gaussian left tail.

For an evolving solution choose any finite initial value of $A$ and set
\begin{equation}\label{eq:filter}
 A'+A=gN,\qquad x=v+A(t),\qquad
 \ell=R+A,\quad b=F+A .
\end{equation}
Write $q(t,x)=p(t,x-A(t))$, extended by zero above $b$. Its full-line equation is
\begin{equation}\label{eq:qeq}
 q_t=q_{xx}+(xq)_x+N(\delta_\ell-\delta_b).
\end{equation}
The sink at $b$ accounts for the jump of the derivative of the zero extension. Translating a second copy of the same solution an additional distance $d(t)$ with $d'=-d$ changes only the initial value of the filter.

Define a measure of fixed mass $m$ by
\begin{equation}\label{eq:measure}
 \mu(\dd y)=q(t,y)\dd y+g^{-1}\one_{(\ell,b)}(y)\dd y,
 \qquad m=1+\Delta/g .
\end{equation}
The interval translates with velocity $A'=gN-A$. Its endpoint fluxes cancel the $N$-terms of \eqref{eq:qeq}. More precisely, for smooth compactly supported tests $\varphi$,
\begin{align}
 \frac{\mathrm d}{\mathrm dt}\int\varphi\dd\mu
 &=\int(\varphi''-y\varphi')\dd\mu+\frac1g\,\mathcal B_A\varphi ,
 \label{eq:augweak}\\
 \mathcal B_A\varphi
 &=F\varphi(b)-R\varphi(\ell)+\varphi'(\ell)-\varphi'(b)
             -\int_\ell^b\varphi(y)\dd y .\label{eq:forcing}
\end{align}
These identities follow by integrating the diffusion and drift over the interval in \eqref{eq:measure}. In particular, its first moment $J=\int y\dd\mu$ satisfies
\begin{equation}\label{eq:mean}
 J'=-J+(F^2-R^2)/(2g).
\end{equation}
Below, unbounded tests in \eqref{eq:augweak} are obtained by cutoff. The moment estimates needed for forward solutions and complete trajectories are proved in Lemma~\ref{lem:moments}.

\section{Exponential averaging}\label{sec:profile}
For the ordinary second primitive one tests \eqref{eq:forcing} against the hinge $(y-x)_+=\max\{y-x,0\}$. In the strip $R<v=x-A<F$ the resulting source is $(F^2-v^2)/2-1$ and the strip supplies $(F-v)/g$ to the absolute slope. After cancelling the common $1/g$, the ratio of the source derivative to the strip slope is $-v/(F-v)$. It diverges at a negative firing threshold. This suggests changing the averaging kernel at the edge.

Choose $c>0$ such that $0<\omega=c(F+c)<1$. Such a choice exists for every $F$, for instance \eqref{eq:fixedrate}. For $r\in\R$ set $K(r)=(1-e^{-cr})\one_{r>0}$ and introduce
\begin{equation}\label{eq:W}
 W(t,x)=\int K(y-x)\,\mu(\dd y),\qquad
 (T f)(x)=\int_0^\infty ce^{-ch}f(x+h)\dd h .
\end{equation}
If $Y$ has distribution $\mu/m$ and $E$ is independent and exponential of rate $c$, then $W(t,x)/m=\mathbb P(Y-E>x)$. For $x<b$ the profile decreases strictly from $m$ to zero, and $W$ vanishes on $[b,\infty)$. In distributions,
\begin{equation}\label{eq:recover}
 W_{xx}-cW_x=c\mu,\qquad
 -W_x=\int_{y>x}ce^{-c(y-x)}\mu(\dd y)\ge g^{-1}L(x-A),
 \quad L(v)=K(F-v)-K(R-v).
\end{equation}
Here $L>0$ for $v<F$. Thus $W$ determines the endpoint $b$, the filter $A$ and the physical density.

\begin{lemma}[Profile equation]\label{lem:profile}
The exponentially averaged profile satisfies
\begin{equation}\label{eq:Weq}
 W_t=W_{xx}+xW_x-W+TW+g^{-1}S(x-A),
\end{equation}
where, off reset and threshold,
\begin{equation}\label{eq:S}
 S(v)=F K(F-v)-R K(R-v)+K'(R-v)-K'(F-v)
                 -\int_R^F K(y-v)\dd y .
\end{equation}
\end{lemma}
\begin{proof}
Test \eqref{eq:augweak} against $K(y-x)$. Its second derivative in $y$ supplies $W_{xx}$. The drift gives $xW_x-\int (y-x)K'(y-x)\dd\mu$. Direct integration gives
\[
 rK'(r)=K(r)-\int_0^\infty ce^{-ch}K(r-h)\dd h .
\]
This accounts for $-W+TW$. The remaining terms are \eqref{eq:S}. A spatial mollification gives the identity distributionally. Its one-sided forms hold at each interface: $W_x$ is continuous, and \eqref{eq:recover} gives its one-sided derivatives. The jump of $W_{xx}$ at reset is $c/g$ and the jump of $S/g$ there is $-c/g$. The opposite jumps cancel at threshold as well. Hence the right-hand side in \eqref{eq:Weq} has a continuous representative locally in $(t,x)$ and gives the classical time derivative for $t>0$. This follows also by integrating the distributional time derivative against a time test and using continuity of $W$.
\end{proof}

\begin{lemma}[Source increment]\label{lem:source}
Set
\begin{equation}\label{eq:kappa}
 \kappa=\max\!\left\{\omega,\,1-\frac{\omega}{e^{c\Delta}-1}\right\}<1.
\end{equation}
For $u\le v<F$,
\begin{equation}\label{eq:sourcebound}
 S(v)-S(u)\le\kappa\max\{L(u),L(v)\}(v-u).
\end{equation}
Either trace at reset is allowed, with the same trace on both sides when $u=v$.
\end{lemma}
\begin{proof}
Write $L_R=1-e^{-c\Delta}$. In the strip $R<v<F$ put $h=F-v$. There $L=1-e^{-ch}$ and
\[
 S=(F+c+c^{-1})L-c-h,\qquad
 \frac{S'}{L}=1-\frac{\omega}{e^{ch}-1}.
\]
Moreover, $L/c\le h$ implies $S\le(F+c)L$. To the left of reset both $L$ and $S$ are their left traces at $R$ times $e^{c(v-R)}$. The left source trace is $S(R^-)=(F+c+c^{-1})L_R-\Delta$, so
\begin{equation}\label{eq:beta}
 \frac{S'}{L}=\beta:=\frac{cS(R^-)}{L_R}
 =1+\omega-\frac{c\Delta}{1-e^{-c\Delta}}<\omega .
\end{equation}
On each open interval $S'\le\kappa L$, and $L$ is monotone there. This proves \eqref{eq:sourcebound} within either interval. Suppose $u<R<v$. With $\theta=e^{-c(R-u)}$ the increment is
\[
 \theta[S(v)-S(R^-)]+(1-\theta)S(v).
\]
The jump at reset is $-c$. The first term is at most $\kappa L(u)(v-R)$. The second is at most $\omega L(v)(R-u)$ by $1-\theta\le c(R-u)$. Their sum gives the claim across reset. One-sided limits give the endpoint cases.
\end{proof}
\section{Contraction of inverse profiles}\label{sec:comparison}
For $0<s<m$ let $X(t,s)$ be the unique $x$ with $W(t,x)=s$, and put $X(t,0)=b(t)$. For two solutions define
\[
 z=X_1-X_2,\qquad e=A_1-A_2,\qquad
 D_c(t)=\sup_{0<s<m} z(t,s)-\inf_{0<s<m}z(t,s).
\]
Changing either initial filter adds a constant in $s$ to $z$. The oscillation is therefore intrinsic to the two physical densities. It satisfies the triangle inequality. If it vanishes, the two profiles are translates. Aligning their endpoints and using \eqref{eq:recover} then gives identical densities.

\begin{theorem}[Pairwise contraction]\label{thm:contraction}
Let two classical probability solutions be defined on a common time interval. Suppose that on every compact time subinterval their left exponential moments of some order strictly greater than $c$ are bounded. Their filters may have arbitrary finite initial values. For every $t\ge t_0$ in this interval,
\begin{equation}\label{eq:osc}
 D_c(t)\le e^{-(1-\kappa)(t-t_0)} D_c(t_0).
\end{equation}
The difference of the filters and the absolute displacement at every level are bounded by
\begin{equation}\label{eq:anchor}
 \sup_{0\le s<m}|z(t,s)|
 \le D_c(t)+e^{-(t-t_0)}
 \left|\frac{J_1(t_0)-J_2(t_0)}m\right|.
\end{equation}
\end{theorem}
\begin{proof}
We first extend the \emph{difference} of the inverses continuously to the closed level interval. At the firing endpoint put $r=b-x$. The flux condition gives $q(t,b-y)=N(t)y+o(y)$ from the interior. Integrating against $K$ and adding the interval contribution gives, for fixed $t>0$,
\begin{align}
 W(t,b-r)&=\frac{c}{2g}r^2+
             \frac{cN(t)-c^2/g}{6}r^3+o(r^3),\notag\\
 X(t,s)&=b-\sqrt{2gs/c}+
             \left(\frac{g^2N(t)}{3c}-\frac g3\right)s+o(s).
 \label{eq:edge}
\end{align}
Continuity at $s=0$ is locally uniform in $t$: for $0<r<\Delta$ the strip alone contributes $g^{-1}\int_0^rK(y)\dd y$.

For the other endpoint write $M_i(h)=\int e^{-hy}\mu_i(\dd y)$, $0\le h\le c+\eta$, choosing $\eta>0$ within the moment hypothesis on the time interval under consideration. Temporarily suppress the subscript $i$. For $x<b$,
\begin{equation}\label{eq:sandwich}
 m e^{c(x-b)}\le m-W(t,x)=\int\min\{1,e^{c(x-y)}\}\dd\mu
 \le e^{cx}M(c).
\end{equation}
The difference between the upper bound and the middle term is supported in $y\le x$ and is at most $e^{(c+\eta)x}M(c+\eta)$ on that time interval. On a compact time interval $b$ is bounded and $M(c)\ge me^{-cb}$. The left inequality drives $X(t,s)$ uniformly to $-\infty$ as $s\uparrow m$. The right asymptotic then gives a jointly continuous extension
\begin{equation}\label{eq:farend}
 z(t,m)=c^{-1}\log[M_2(c)/M_1(c)] .
\end{equation}

Consider an upper extremum $d=z(t,s)$ on $[0,m]$. At any such contact $d\ge e$ and
\begin{equation}\label{eq:trap}
 W_1(t,x)\le W_2(t,x-d)\qquad(x\in\R).
\end{equation}
This follows from the inverse inequalities at all positive levels and continuity. We show that the derivative at the \emph{fixed} contact level obeys
\begin{equation}\label{eq:jet}
 z_t(t,s)\le-d+\kappa(d-e).
\end{equation}

\emph{Interior levels.} Here $W_x<0$ and the implicit function theorem applies, with a one-sided second derivative in $s$ at reset. At $x=X(t,s)$ the evolution reads
\[
 X_t=\frac{X_{ss}}{X_s^2}-X+
       \big[s-(TW)(X)-S(X-A)/g\big]X_s .
\]
The two inverse slopes at contact have the same value $k<0$, and $z_{ss}\le0$. At a reset level use the same side in $s$ for both second derivatives, with the corresponding source trace. Both sides give the same time derivative by Lemma~\ref{lem:profile}. Positivity and translation invariance of $T$ imply $(TW_1)(X_1)\le(TW_2)(X_2)$ by \eqref{eq:trap}. Set $v_i=X_i-A_i$, so $v_1-v_2=d-e\ge0$. Subtraction yields
\[
 z_t\le-d+\frac{|k|}{g}[S(v_1)-S(v_2)].
\]
Both profiles give $|k|L(v_i)/g\le1$ by \eqref{eq:recover}. Lemma~\ref{lem:source} proves \eqref{eq:jet}.

\emph{Zero level.} Now $d=e$. By \eqref{eq:edge}, maximality at $s=0$ implies $N_1(t)\le N_2(t)$. Thus $e'=g(N_1-N_2)-e\le-e$.

\emph{Far-left endpoint.} At $s=m$, translate the second measure by $d$ to obtain $\widetilde\mu_2$. Write $\widetilde M_2(h)=e^{-hd}M_2(h)$, so $M_1(c)=\widetilde M_2(c)=:M$. By \eqref{eq:trap}, the exponential-displaced variable of the first solution is stochastically smaller than the translated variable of the second. For $0<h<c$, take expectations of the decreasing function $x\mapsto e^{-hx}$ and cancel the common factor $\mathbb{E}[e^{hE}]=c/(c-h)$. It follows that $M_1(h)\ge\widetilde M_2(h)$. At $h=c$ the two sides are equal. Left differentiation with $d$ held fixed therefore gives
\begin{equation}\label{eq:tiltorder}
 \int y e^{-cy}\mu_1(\dd y)\ \ge\
 \int y e^{-cy}\widetilde\mu_2(\dd y).
\end{equation}
The moment hypothesis permits this differentiation. It also permits the test $\varphi(y)=e^{-cy}$ in \eqref{eq:augweak}, which gives
\begin{align}
 \partial_t M_i(c)&=c^2M_i(c)+c\int ye^{-cy}\mu_i(\dd y)
                       +B e^{-cA_i}/g,\label{eq:tiltODE}\\
 B&=(F+c+c^{-1})e^{-cF}-(R+c+c^{-1})e^{-cR}. \notag
\end{align}
For the time derivative continue the translation locally with velocity $-d$, as in \eqref{eq:filter}. Its moment then satisfies \eqref{eq:tiltODE} with filter $A_2+d$. Differentiating \eqref{eq:farend} at the contact time gives
\[
 z_t(t,m)+d
 =\frac{\partial_t\widetilde M_2(c)-\partial_t M_1(c)}{cM}
 \le \frac{(-B)_+e^{-cA_1}}{cgM}\,[1-e^{-c(d-e)}],
\]
where $r_+=\max\{r,0\}$. The strip in $\mu_1$ contributes $e^{-cA_1}(e^{-cR}-e^{-cF})/(cg)$ to $M$. Thus the last expression is at most $\beta_+(d-e)$, since
\[
 \frac{-cB}{e^{-cR}-e^{-cF}}=\beta
\]
by \eqref{eq:beta}. As $\beta_+\le\kappa$, this proves \eqref{eq:jet} at the far end. Interchanging the solutions gives the reverse inequality at a minimum for the same affine function of $z$ and $e$.

It remains to propagate these contact inequalities. Put $\lambda=1-\kappa$. On a finite interval start scalar upper and lower barriers at $\max z(t_0,\cdot)+\varepsilon$ and $\min z(t_0,\cdot)-\varepsilon$, and solve
\[
 u'=-\lambda u-\kappa e+\varepsilon,\qquad
 l'=-\lambda l-\kappa e-\varepsilon .
\]
At a first contact the time derivative at the contact level contradicts \eqref{eq:jet} or its lower counterpart. Joint continuity on the compact level interval assures attainment. The barrier gap solves $(u-l)'=-\lambda(u-l)+2\varepsilon$. Sending $\varepsilon$ to zero gives \eqref{eq:osc}, including zero initial oscillation. The proof uses derivatives only at positive times, so continuity includes the initial time.

Finally $X(t,s)$ is the decreasing quantile of $Y-E$ with mass coordinate $s$. Consequently $m^{-1}\int_0^m X(t,s)\dd s=J(t)/m-1/c$. The average of $z$ lies between its extrema and by \eqref{eq:mean} decays exactly as $e^{-(t-t_0)}$. This gives \eqref{eq:anchor}.
\end{proof}

For the stationary comparator set $A_*=gN_*$, $\ell_*=R+A_*$, $b_*=F+A_*$, and $q_*(x)=p_*(x-A_*)$ with its zero extension. A star on an augmented quantity denotes evaluation at this pair. Write
\[
 E_A=A-A_*,\qquad \Psi_c=W/c,\qquad
 \Psi_0(t,x)=\int(y-x)_+\mu_t(\dd y).
\]
In either case $\mu=(\partial_{xx}-c\partial_x)\Psi_c$, with $c=0$ for the ordinary second primitive. Horizontal trapping, \eqref{eq:anchor} and $\|\partial_x W_*\|_\infty\le cm$ give
\begin{equation}\label{eq:filtered}
 |E_A(t)|+\|\Psi_c(t)-\Psi_{c,*}\|_\infty\le C e^{-\lambda t},
 \qquad \lambda=1-\kappa .
\end{equation}
Choosing $\omega=1/2$ gives \eqref{eq:fixedrate}. Notice that the coupling enters the augmented measure but cancels from the comparison exponent.

For $F>0$ we may also pass to $c\downarrow0$ in \eqref{eq:filtered}. Indeed, \eqref{eq:sandwich} bounds each initial inverse between $c^{-1}\log((m-s)/M_i(c))$ and $b_i+c^{-1}\log((m-s)/m)$. The terms depending on $s$ cancel upon subtraction. Since $c^{-1}\log(M_i(c)/m)\to-J_i/m$, the initial displacements are bounded uniformly for small $c$. The constant in \eqref{eq:filtered}, obtained from \eqref{eq:anchor}, can therefore be chosen uniformly. At each $x$, $K(y-x)/c\to(y-x)_+$ with that hinge as a majorant. Also $1-\kappa\to\min\{1,F/\Delta\}$. Taking the limit at every $t,x$ gives \eqref{eq:filtered} for $\Psi_0$ with this exponent. The original second primitive is thus a limiting case of the comparison.
\section{Classical solutions and their moments}\label{sec:estimates}
We now establish the estimates used for the physical solutions. All Gaussian formulas below apply to zero extensions on the full line. They follow by testing the distributional equations against the backward Gaussian evolution of a smooth compactly supported test. Spatial cutoffs can be removed on finite time intervals by Gaussian decay of the test and its derivatives. This argument for finite measures also justifies Duhamel's formula before moment estimates are available.

\begin{lemma}[Firing-rate bound and continuation]\label{lem:flux}
Replace $gN$ in the drift by any continuous prescribed $I(t)\ge0$, keeping the threshold flux and reset source. For classical probability solutions from the data of Theorem~\ref{thm:main}, $0\le N(t)\le C(R,F,p_0)$ on their interval of existence. In the nonlinear problem the classical solution exists uniquely for all positive times.
\end{lemma}
\begin{proof}
Take a smooth nondecreasing $\psi$ equal to zero on $v\le R$ and to one on $v\ge F$. Testing \eqref{eq:weak} gives, with $C_\psi=\|\psi''-v\psi'\|_\infty$,
\[
 \int_s^t N(u)\dd u\le1+C_\psi(t-s).
\]
For a point $d\in(R,F)$ near threshold put $Q(v)=e^{-v^2/2}\int_v^F e^{y^2/2}\dd y$. It satisfies $Q(F)=0$, $Q'(F)=-1$, $Q''+(vQ)'=0$. Choose $d$ so $Q'\le0$ on $[d,F]$. Choose $0<h_0\le1$ so that $d-e^{-h}R\ge(d-R)/2$ for $0\le h\le h_0$.

The free Gaussian with input $I$ over $h=t-s$ has variance $\sigma_h^2=1-e^{-2h}$ and mean $e^{-h}y-\int_s^t e^{-(t-u)}I(u)\dd u$ from starting point $y$. In the full-line equation the source is $N(\delta_R-\delta_F)$. Start at $\max(0,t-h_0)$ and drop the threshold sink to bound $p(t,d)$. The initial contribution is bounded by the supremum of the $h_0$-time Gaussian for $t\ge h_0$ and by $e^{h_0}\|p_0\|_\infty$ for smaller $t$. The kernel from reset is bounded by $C h^{-1/2}\exp[-(d-R)^2/(16h)]$ at $d$ since $I\ge0$. The count bound therefore controls $p(t,d)$ uniformly. On $[d,F]$, $Q''+[(v+I)Q]'=I Q'\le0$. A fixed multiple of $Q$ dominates the left boundary and the initial data, which vanish near $F$. Parabolic comparison followed by division by $F-v$ gives the claimed estimate at $F$.

For the nonlinear equation translate the normalized voltage to put threshold at zero. In the notation of \cite{CGGS} the reset is $R-F<0$, $b_0=-F$ and the coupling is $-g<0$. The data and their derivative decay at $-\infty$, are smooth through reset and vanish near threshold, so the initial jump is compatible with $N(0)=0$. The local construction and continuation criterion of \cite[Theorems~3.1 and 4.2]{CGGS} give a unique classical solution and allow continuation through finite times as long as the flux is bounded. The Stefan time is $\tau=(e^{2t}-1)/2$ and their flux is $M(\tau)=e^{-2t}N(t)$. The flux balance conserves mass. For positivity, convex approximation on the open half-line gives the Kato inequality for $|p|$, with reinjection bounded above by $|N|\delta_R$. The interior threshold trace is $\partial_v|p|(F^-)=-|N|$, since $p(F-r)=Nr+o(r)$. Integration therefore gives $\int |p(t)|\le\int |p_0|=1$. Conservation of signed mass then implies positivity. The boundary condition then gives $N\ge0$. We may apply the first part with $I=gN$ on each finite subinterval of the maximal interval. The resulting uniform bound proves continuation for every $F$.
\end{proof}

Write $\phi_\sigma$ for the centered Gaussian density of variance $\sigma^2$, $\gamma=\phi_1$, and set
\begin{equation}\label{eq:kernels}
 G_h(x,y)=\phi_{\sigma_h}(x-e^{-h}y),\qquad
 L_h(x,D)=G_h(x,R+D)-G_h(x,F+D),\qquad h>0 .
\end{equation}
Denote the integral operator with kernel $G_h$ by $P_h$. Equation \eqref{eq:qeq} gives
\begin{equation}\label{eq:duhamel}
 q(t)=P_{t-s}q(s)+\int_s^t N(u)L_{t-u}(\cdot,A(u))\dd u .
\end{equation}

\begin{lemma}[Left tails]\label{lem:moments}
For the forward solutions of Theorem~\ref{thm:main}, $A$ and $N$ are bounded, and $\int(1+y^2+e^{-ky})\,\mu_t(\dd y)$ is uniformly bounded in $t$ for each $k>0$. The same moment conclusion holds for a complete classical probability solution with bounded flux and uniformly bounded second moment, using its bounded filter.
\end{lemma}
\begin{proof}
The filter bound follows from \eqref{eq:filter} and Lemma~\ref{lem:flux}. For a complete solution take $A(t)=g\int_{-\infty}^t e^{-(t-u)}N(u)\dd u$. Write $\|\cdot\|_{w_k}$ for the $L^1$ norm with weight $1+y^2+e^{-ky}$. For bounded $D$, the Gaussian moment formula gives $\|L_h(\cdot,D)\|_{w_k}\le C_k$ for $h\le1$. For $h\ge1$ integrate $\partial_yG_h=e^{-h}(x-e^{-h}y)G_h/\sigma_h^2$ between $R+D$ and $F+D$ to bound this norm by $C_k e^{-h}$. For compact initial data the Gaussian evolution has bounded $w_k$-moment, uniformly in its duration. Applying \eqref{eq:duhamel} and adding the bounded strip proves the forward estimate. Formula \eqref{eq:stat} gives the same moments at equilibrium.

For a complete solution start \eqref{eq:duhamel} at $t-H$. Its history converges as $H\to\infty$ in $L^1(w_k)$, with a bound uniform in $t$. The free part converges in ordinary $L^1$ to $\gamma$. Indeed for $H\ge1$,
$\|G_H(\cdot,y)-\gamma\|_1\le C(e^{-H}|y|+e^{-2H})$ by translating and changing variance, and the starting first absolute moments are uniformly bounded. Equality of the unweighted limits identifies $q(t)$ with the sum of $\gamma$ and the limiting history. This supplies the claimed exponential moments on the whole time axis.
\end{proof}

The comparison also gives uniqueness directly among classical probability solutions satisfying the stated flux balance. On a finite common interval their continuous fluxes and filters are bounded, and the forward Gaussian estimate just proved supplies the left exponential moments from the initial datum. Starting with the same datum and filter gives $D_c(0)=0$ and $J_1(0)=J_2(0)$. Equations \eqref{eq:osc}, \eqref{eq:anchor} and \eqref{eq:recover} identify the solutions.

\section{Recovery of the boundary flux and the density}\label{sec:physical}
Take the stationary comparator. By Lemma~\ref{lem:moments}, the hypotheses of Theorem~\ref{thm:contraction} hold. Fix either choice in \eqref{eq:filtered}, with $0<\lambda\le1$ and $c=0$ permitted for $F>0$. Write $n=N-N_*$. The filter equation reads $E_A'+E_A=gn$. Decay of a function alone gives little control of its derivative. Boundary integral equations for the firing rate underlie the Stefan construction of \cite[Sect.~3]{CGGS}. Here the boundary condition gives a short-time estimate on $n$ that preserves the full decay exponent.

\begin{lemma}[Trace estimate]\label{lem:trace}
Under \eqref{eq:filtered}, $|n(t)|\le C e^{-\lambda t}$ for all $t\ge0$.
\end{lemma}
\begin{proof}
For $t\ge1$ take the symmetric spatial derivative of \eqref{eq:duhamel} at $b(t)$ with initial time $t-1$. The exterior derivative is zero and the interior derivative is $-N(t)$. Thus
\begin{equation}\label{eq:trace}
 -\tfrac12 N(t)=\partial_x P_1 q(t-1)(b(t))
       +\int_{t-1}^t N(s) H(t,s)\dd s,\quad
 H(t,s)=\partial_x L_{t-s}(b(t),A(s)).
\end{equation}
Here and below $\partial_x L_{h}(x,D)$ differentiates the observation point. To justify the identity write $h=t-s$. For the threshold Gaussian the offset $b(t)-e^{-h}b(t-h)$ is $O(h)$ because $b$ is bounded and Lipschitz. With $D_\varepsilon f(x)=[f(x+\varepsilon)-f(x-\varepsilon)]/(2\varepsilon)$, evenness gives $D_\varepsilon\phi_{\sigma_h}(0)=0$. At offset $\xi$ we have $|D_\varepsilon\phi_{\sigma_h}(\xi)|\le|\xi|\,\|\phi_{\sigma_h}''\|_\infty$. The bound here is $C h^{-1/2}$ for $h\le1$. The reset offset tends uniformly to $\Delta$ at short lags, and for small $\varepsilon$ its difference quotient is bounded there by a Gaussian derivative away from zero. Both bounds are integrable in $h$. Dominated convergence proves \eqref{eq:trace} and also $|H(t,t-h)|\le Ch^{-1/2}$.

Subtract the stationary identity and first consider the initial term. In distributions,
\[
 q-q_*=(\partial_{yy}-c\partial_y)(\Psi_c-\Psi_{c,*})
       -g^{-1}(\one_{(\ell,b)}-\one_{(\ell_*,b_*)}).
\]
At lag one the mixed Gaussian derivatives $\partial_y^j\partial_x G_1$, $0\le j\le2$, are integrable in $y$ uniformly in the observation point. The $L^1$ norm of the strip difference is bounded by $2|E_A|$. Moving the observation point in $\partial_xP_1 q_*$ costs at most $C|E_A(t)|$. Integration by parts and \eqref{eq:filtered} now bound the initial-term difference by $C e^{-\lambda t}$.

Fix $0<\delta<1$ sufficiently small. On $t-1\le s\le t-\delta$, the kernel and its $s$-derivative are bounded by $C_\delta$, as $A'$ is bounded. Replacing both moving locations by stationary ones costs at most $C_\delta (|E_A(t)|+|E_A(s)|)$. In the integral of $n(s)H(t,s)$ substitute $n=(E_A'+E_A)/g$ and integrate by parts. This bounds the entire long-lag difference by $C_\delta e^{-\lambda t}$.

On $0<h<\delta$ the offset of each source differs from its stationary value by
\[
 E_A(t)-e^{-h}E_A(t-h)
 =g\int_{t-h}^t e^{-(t-u)}n(u)\dd u.
\]
The Gaussian second derivative is bounded by $Ch^{-3/2}$. Hence, writing $H_*(h)=\partial_x L_h(b_*,A_*)$,
\[
 |H(t,t-h)-H_*(h)|
 \le C h^{-1/2}\sup_{t-\delta\le u\le t}|n(u)|.
\]
Together with the bound on $H$ itself this gives from \eqref{eq:trace}
\begin{equation}\label{eq:absorb}
 |n(t)|\le C_\delta e^{-\lambda t}
        +C\sqrt\delta\,\sup_{t-\delta\le u\le t}|n(u)|.
\end{equation}
The last $C$ is independent of sufficiently small $\delta$. Choose $\delta$ so that $C\sqrt\delta e^{\lambda\delta}<1/2$. Multiplication by $e^{\lambda t}$ and the supremum over $1\le t\le T$, including the bounded initial unit interval in the running supremum, give a bound independent of $T$. This proves the lemma.
\end{proof}

Write $\|\cdot\|_w$ for the $L^1$ norm with weight $1+x^2$. Subtract the stationary version of \eqref{eq:duhamel}, starting at zero. The free term is $O(e^{-t})$ in this norm. Indeed the initial signed measure $\xi=q(0)-q_*$ has zero mass and finite second absolute moment. For $t\ge1$ subtract $G_t(x,0)$ in its kernel integral. A shift by $d$ of a Gaussian with variance in $[1-e^{-2},1]$ gives a weighted $L^1$ difference of at most $C(|d|+d^2)$, using a derivative bound if $|d|\le1$ and the sum of the norms otherwise. Taking $d=e^{-t}y$ proves the estimate.

The two history integrands are $n(s)L_h(\cdot,A(s))$ and $N_*[L_h(\cdot,A(s))-L_h(\cdot,A_*)]$, with $h=t-s$. For $h\le1$ their weighted norms are at most $C|n(s)|$ and $Ch^{-1/2}|E_A(s)|$, using \eqref{eq:kernels}. For $h\ge1$, uniformly in bounded source shifts $D$,
\begin{equation}\label{eq:longkernel}
 L_h(\cdot,D)=\Delta e^{-h}\gamma'+O_{L^1(w)}(e^{-2h}),
 \qquad \|\partial_D L_h(\cdot,D)\|_w\le C e^{-2h}.
\end{equation}
Taylor expansion in the two means gives the first formula, since the difference of the means is $-\Delta e^{-h}$ and $\sigma_h^2-1=-e^{-2h}$. For the second, differentiate each translated Gaussian and take their difference. The weighted first, second and third Gaussian derivatives are bounded uniformly for these variances and bounded means, justifying the remainders. All short histories and all long remainders are $O(e^{-\lambda t})$ by Lemma~\ref{lem:trace} and \eqref{eq:filtered}. The sole large-lag term of order $e^{-h}$ is proportional to
\[
 e^{-t}\int_0^{t-1}e^s n(s)\dd s
 =g^{-1} e^{-t}\,[e^{t-1}E_A(t-1)-E_A(0)] .
\]
It has the same bound even at $\lambda=1$. This proves $\|q(t)-q_*\|_w\le C e^{-\lambda t}$ for $t\ge1$. Returning to $p(t,v)=q(t,v+A(t))$ costs at most a bounded translation in the weighted norm and $C|E_A(t)|$ for the stationary translate. The latter follows from \eqref{eq:stat}, which gives $\|q_*'\|_w<\infty$ for the zero extension. Lemma~\ref{lem:moments} covers the initial interval. Rescaling the voltage proves Theorem~\ref{thm:main}. These exponents are sufficient rates for the two observables.

\begin{corollary}[Complete trajectories]\label{cor:rigid}
Every complete classical probability solution of \eqref{eq:model} with bounded firing rate and uniformly bounded second moment is stationary.
\end{corollary}
\begin{proof}
Use the bounded past filter of Lemma~\ref{lem:moments}. By that lemma and \eqref{eq:sandwich}, the initial inverse displacement from equilibrium is bounded uniformly over past times $t_0$: the logarithmic terms in $m-s$ cancel, $b(t_0)$ is bounded and the $c$-moments are bounded above and away from zero. The barycentres are bounded as well. Sending $t_0\to-\infty$ in \eqref{eq:osc} and \eqref{eq:anchor} gives $X=X_*$ at each fixed time. The endpoints recover $A=A_*$ and \eqref{eq:recover} recovers $p=p_*$. Its stationary current balances a strictly positive firing flux.
\end{proof}

\section*{Statements and Declarations}
\textbf{Formal verification.} The mathematical results, including Theorems~\ref{thm:main} and~\ref{thm:contraction} and Corollary~\ref{cor:rigid}, have been formalized in Lean~4 (version 4.36.0) \cite{Lean4}, using mathlib \cite{Mathlib}. The formal proof archive records successful compilation, kernel replay of the three principal modules, and a theorem-by-theorem correspondence with the manuscript. The principal declarations depend only on the standard Lean axioms \texttt{propext}, \texttt{Classical.choice}, and \texttt{Quot.sound}. No additional axioms or admitted proofs occur in their dependency closures.

\textbf{Use of generative AI.} OpenAI’s ChatGPT was used, under the author’s direction, to assist with proof development, critical examination of the author's arguments, literature research, and manuscript preparation. It was also used to formalize and verify the results of the paper in Lean. The author takes full responsibility for the mathematical results and the final manuscript.

\textbf{Code availability.} The companion Lean proof source, theorem crosswalk and recorded verification outputs are supplied as ancillary material.

\textbf{Data availability.} No datasets were generated or analysed in this theoretical study.

\textbf{Funding.} No funding was received for this work.
\textbf{Competing interests.} The author has no competing interests relevant to this article.

\bibliographystyle{cmp-numeric}
\bibliography{references}

\begin{thebibliography}{99}

\bibitem{Spectral}
C{\'a}ceres, M.~J., Ca{\~n}izo, J.~A., Ramos-Lora, A.: On the asymptotic behavior of the {NNLIF} neuron model for general connectivity strength. Comm. Math. Phys. \textbf{406}, 115 (2025). \url{https://doi.org/10.1007/s00220-025-05287-5}. \href{https://arxiv.org/abs/2401.13534}{arXiv:2401.13534}

\bibitem{CCP}
C{\'a}ceres, M.~J., Carrillo, J.~A., Perthame, B.: Analysis of nonlinear noisy integrate \& fire neuron models: blow-up and steady states. J. Math. Neurosci. \textbf{1}, 7 (2011). \url{https://doi.org/10.1186/2190-8567-1-7}. \href{https://arxiv.org/abs/1010.4683}{arXiv:1010.4683}

\bibitem{CRSSDelay}
C{\'a}ceres, M.~J., Roux, P., Salort, D., Schneider, R.: Global-in-time solutions and qualitative properties for the {NNLIF} neuron model with synaptic delay. Comm. Partial Differential Equations \textbf{44}(12), 1358--1386 (2019). \url{https://doi.org/10.1080/03605302.2019.1639732}

\bibitem{CGGS}
Carrillo, J.~A., Gonz{\'a}lez, M. d.~M., Gualdani, M.~P., Schonbek, M.~E.: Classical solutions for a nonlinear {Fokker--Planck} equation arising in computational neuroscience. Comm. Partial Differential Equations \textbf{38}, 385--409 (2013). \url{https://doi.org/10.1080/03605302.2012.747536}. \href{https://arxiv.org/abs/1109.1298}{arXiv:1109.1298}

\bibitem{CPS}
Carrillo, J.~A., Perthame, B., Salort, D., Smets, D.: Qualitative properties of solutions for the noisy integrate and fire model in computational neuroscience. Nonlinearity \textbf{28}(9), 3365--3388 (2015). \url{https://doi.org/10.1088/0951-7715/28/9/3365}

\bibitem{CRouxSurvey}
Carrillo, J.~A., Roux, P.: Nonlinear partial differential equations in neuroscience: from modeling to mathematical theory. Math. Models Methods Appl. Sci. \textbf{35}(2), 403--584 (2025). \url{https://doi.org/10.1142/S0218202525400044}

\bibitem{Lean4}
de~Moura, L., Ullrich, S.: The {Lean 4} theorem prover and programming language. In: Automated Deduction -- {CADE} 28, Lecture Notes in Computer Science 12699, pp. 625--635. Springer, Cham (2021). \url{https://doi.org/10.1007/978-3-030-79876-5_37}

\bibitem{RieutordSalort}
Rieutord, C., Salort, D.: Asymptotic dynamics of inhibitory networks for the {NNLIF} Model in the large-delay limit. Preprint, \href{https://arxiv.org/abs/2606.17611v2}{arXiv:2606.17611v2} [math.AP] (2026)

\bibitem{RouxSalort}
Roux, P., Salort, D.: Towards a further understanding of the dynamics in the excitatory {NNLIF} neuron model: blow-up and global existence. Kinet. Relat. Models \textbf{14}(5), 819--846 (2021). \url{https://doi.org/10.3934/krm.2021025}

\bibitem{Mathlib}
{The mathlib Community}: The {Lean} mathematical library. In: Proceedings of the 9th {ACM} {SIGPLAN} International Conference on Certified Programs and Proofs, pp. 367--381. ACM, New York (2020). \url{https://doi.org/10.1145/3372885.3373824}

\end{thebibliography}
\end{document}